\documentclass[12pt]{amsart}
\usepackage{Baskervaldx, amssymb, graphicx, caption, subcaption, amsmath, array, pdfsync, tikz, tikz-cd, color, url, float, enumerate, geometry, mathrsfs, verbatim, mathtools, extarrows}
\usepackage[baskervaldx,cmintegrals,bigdelims,vvarbb]{newtxmath}
\usepackage[cal=cm]{mathalfa}
\usepackage[all]{xy}

\usetikzlibrary{calc}

\title{On some Birational Invariants of Symmetric Squares of Curves}
\author{Elham Izadi, Olivier Martin, and Jiacheng Zhang }
\date{\today}

\usepackage[hyperfootnotes=false]{hyperref}
\hypersetup{
  colorlinks= true,
  linkcolor=[RGB]{0,89,42},
  urlcolor=[RGB]{0,89,42},
  citecolor=[RGB]{0,89,42}
}

\newtheorem{thm}{Theorem}
\numberwithin{thm}{section}

\newtheorem{lem}[thm]{Lemma}
\newtheorem{prop}[thm]{Proposition}

\newcommand{\hr}[2]{\hyperref[#1]{#2}}

\newtheorem{Lthm}{Theorem}

\newtheorem{Lcor}[Lthm]{Corollary}

\theoremstyle{definition}
\newtheorem{remark}[thm]{Remark}

\newtheorem{example}[thm]{Example}
\newtheorem{definition}[thm]{Definition}

\def\P{{\mathbb P}}

\def\C{{\mathbb C}}

\def\tZ{\widetilde{Z}}

\def\min{{\mathrm{min}}}
\def\max{{\mathrm{max}}}

\def\Alb{{\mathrm{Alb}}}

\def\ra{{\rightarrow}}

\def\deg{{\mathrm{deg}}}

\def\irr{{\mathrm{irr}}}

\def\corrdeg{{\mathrm{corr.deg}}}

\def\gon{{\mathrm{gon}}}
\def\min{{\mathrm{min}}}

\def\Jac{{\mathrm{Jac}}}

\def\dim{{\mathrm{dim}}}

\def\Sym{{\mathrm{Sym}}}

\def\autocorr{{\mathrm{autocorr}}}

\begin{document}

\maketitle
\vspace{-20pt}

\begin{abstract}
    We study measures of irrationality and association for symmetric squares of curves, extending various results of Bastianelli. In particular, we compute the degree of irrationality of symmetric squares of trigonal curves of genus $\geq 10$, bielliptic curves of genus $\geq 9$, and very general $k$-gonal curves of genus $>\max(4(k^2-1)/3-3k+3,k^2)$. We give a lower bound on the correspondence degrees $\text{corr.deg}(\Sym^2C,\Sym^2D)$ and $\text{corr.deg}(\Sym^2C,\mathbb{P}^1\times D)$ in terms of the genus of $C$ and $D$. Finally, we compute $\text{corr.deg}(\Sym^2C,\Sym^2D)$ and $\text{autocorr}(\Sym^2 C)$ for very general $k_C$ and $k_D$-gonal curves of large genera.
\end{abstract}

\section*{Introduction}

The degree of irrationality of a variety $X$, introduced by Heinzer and Moh \cite{MohHeinzer}, is a quantitative measure of how far $X$ is from being rational. It is defined as 
\[\irr(X)\coloneqq\min\{\deg(F)\;|\; F\colon X\dashrightarrow \mathbb{P}^{\dim X}\text{ dominant}\}.\]
$X$ is rational if and only if $\irr(X)=1$. When $X$ is a curve, $\irr(X)$ is a classical invariant called the gonality $\gon(X)$ of $X$.

Heinzer and Moh studied the minimal degree of the function field of a variety over a purely transcendental subfield. Yoshihara \cite{Yoshi} provided bounds on the degree of irrationality of some elliptic surfaces and smooth surfaces in $\P^3$. Later on, Bastianelli, Cortini, and De Poi generalized M. Noether's theorem on the gonality of smooth plane curves to very general surfaces in $\mathbb{P}^3$ \cite{ItalyII}, and Bastianelli, De Poi, Ein, Lazarsfeld, and Ullery studied this invariant for degree $d$ hypersurfaces in any dimensions in \cite{Italy}. In particular, they proved that the degree of irrationality of a very general hypersurface of dimension $n$ and degree $d\geq 2n+1$ is $d-1$. We refer to the survey \cite{2025primermeasuresirrationality} for the history and current development around the study of the degree of irrationality and related invariants.

In the first part of this paper, we are concerned with the degree of irrationality of symmetric squares of algebraic curves. Let $C$ be a smooth projective curve of genus $g$ over $\mathbb{C}$. When $C$ is non-hyperelliptic, the symmetric square $\Sym^2 C$ of $C$ is a minimal surface of general type; Mendes Lopes, Pardini, and Pirola gave an interesting birational characterization of $\Sym^2 C$ in \cite{mendeslopespardinipirola}, which was later generalized to $\Sym^k C$ by S\'aez in \cite{Saez}.

In \cite{Bastianelli}, Bastianelli showed that, for a very general curve $C$ in $\mathcal{M}_g$ with $g\ge 4$, $\Sym^2 C$ has degree of irrationality at least $g-1$ (See \cite[Theorem 1.3]{Bastianelli}). As observed by Bastianelli in \cite[Proposition 6.1]{{Bastianelli}}, it immediately follows from the work of Alzati and Pirola in \cite{holomorphiclength} that $\irr(\Sym^k C)\ge k+1$ for $C$ of genus $g\ge k\ge 2$ (also see \cite{ColomboMartinNaranjoPirola} for lower bounds on the degree of irrationality of subvarieties of very general abelian varieties).

To prove Theorem 1.3 of \cite{Bastianelli}, Bastianelli showed that the existence of a low degree dominant rational map from $\Sym^2 C$ to $\mathbb{P}^2$ gives rise to an element in the Brill-Noether locus $W^r_d(C) :=\{L\in \operatorname{Pic}^d(C)\colon h^0(L)\ge r+1\}$ for a $d$ such that $\rho(g,r,d)<0$, contradicting the genericity of $C\in \mathcal{M}_g$.

When $C$ admits a low degree map $\eta: C \longrightarrow \mathbb{P}^1$, one obtains a low degree map $\text{Sym}^2\eta: \Sym^2C\longrightarrow \mathbb{P}^2$. It is natural to expect that when $\deg(\eta)$ is small compared to the genus of $C$ and $C$ is sufficiently general among curves of gonality $\deg(\eta)$, then $\text{irr}(\Sym^2C)=\deg(\eta)^2$ and the only map of minimal degree is $\Sym^2\eta$. In the case where $C$ is hyperelliptic, $\irr(\Sym^2 C)=4$ when $g\ge 3$ \cite[Theorem 1.2]{Bastianelli}, and $\irr(\Sym^2 C)=3$ when $g=2$ \cite{huang2026degreeirrationalityabeliansurfaces} (see also \cite{AbelianChen,AbelianMartin,moretti2026polarizeddegreeirrationalityk3,moretti2026picardbundlesdegreeirrationality}). This illustrates that a genus bound strictly higher than $g\geq 2$ is needed for the equality $\text{irr}(\Sym^2C)=\text{gon}(C)^2$ to hold for a general curve.

Our first theorem is motivated by \cite[Theorem 1.2]{Bastianelli} and \cite[Theorem B]{ChenMartin} and confirms the expectation that the degree of irrationality of $\Sym^2C$ is computed by natural maps in the case of trigonal, bi-elliptic, and $k$-gonal curves of large genera. We separate these statements since the results hold without any genericity assumptions for the first two classes of curves (see Example \ref{genericity}).
\begin{Lthm}{\label{A}}
\begin{enumerate}
    \item For \textbf{any} smooth trigonal curve $C$ of genus $g_C$, we have
\begin{enumerate}
\item $g_C-1\le \irr(\Sym^2C)\le 9$ if $5\le g_C\le 9$, and
\item $\irr(\Sym^2C)=9$ if $g_C\ge 10$. Moreover, if $g_C\geq 11$, the only map of minimal degree is the symmetric square of the trigonal map.
\end{enumerate}
    \item For \textbf{any} smooth bi-elliptic curve $C$ of genus $g_C$, we have \begin{enumerate}
    \item $g_C-1\le \irr(\Sym^2C)\le 8$ if $5\le g_C\le 8$, and
    \item $\irr(\Sym^2C)=8$ if $g_C\ge 9$. Moreover, if $g_C\geq 10$ the only map of minimal degree is the symmetric square of the bielliptic cover composed with a degree $2$ rational map $\textup{Sym}^2E\dashrightarrow \mathbb{P}^2$.
\end{enumerate}
\item Consider an integer $k\geq 4$ and a very general $k$-gonal curve $C$ of genus $$g_C>\max\left(\frac{4}{3}(k^2-1)-3k+2,k^2\right).$$ We have $\textup{irr}(\textup{Sym}^2 C)=k^2$. Moreover, if $g_C> 4k^2/3-3k+2$, the only map of minimal degree is the symmetric square of the gonal map.
\end{enumerate}
\end{Lthm}
Note that when claiming uniqueness of the map of minimal degree we mean up to post and pre composition by birational maps.

\begin{example}\label{genericity}
Unlike in (1), (2), and \cite[Theorem 1.2]{Bastianelli}, some genericity assumption is essential in (3) of Theorem \ref{A}. For example, if $C'$ is a smooth trigonal curve of genus $3$, then $\textup{Sym}^2C'$ has a dominant rational map of degree $6$ to $\mathbb{P}^2$ taking $p+p'$ to the line they span in the canonical embedding. In other words, this is the Gauss map of the theta divisor of $\Jac(C')$. Now if $C\longrightarrow C'$ is a general large genus double cover of $C'$, we have $\text{gon}(C)=6$ and $\text{Sym}^2C$ has degree of irrationality at most $24$.
\end{example}

Generalizing the degree of irrationality, in \cite{LazarsfeldMartinI} Lazarsfeld and the second author introduced the correspondence degree between two varieties $X$ and $Y$ of the same dimension as
$$\corrdeg(X,Y)=\underset{Z}{\min}\{\deg(a)\cdot \deg(b)\},$$
where the minimum is taken over all correspondences between $X$ and $Y$, namely, smooth irreducible varieties $Z$ with generically finite maps $a\colon Z\rightarrow X$ and $b\colon Z\rightarrow Y$.

Suppose $W$ is another smooth projective variety of the same dimension. Then, taking the fiber product over $W$ of a correspondence between $X$ and $W$, and a correspondence between $W$ and $Y$, one obtains 
\[\corrdeg(X,Y)\le\corrdeg(X,W)\cdot \corrdeg(W,Y),\]
so that $\log(\corrdeg(\cdot, \cdot))$ is a metric on the set of birational equivalence classes. In particular, when $W$ is a projective space of dimension $\dim X=\dim Y$, we obtain
\[\corrdeg(X,Y)\le\irr(X)\cdot \irr(Y).\]
We interpret equality as stating that $X$ and $Y$ are maximally ``birationally independent". In \cite{LazarsfeldMartinI}, Lazarsfeld and the second author showed that equality holds for two very general curves or very general hypersurfaces of dimension $n$ and degrees $d,e\ge 2n+2$.

Using techniques developed in \cite{Bastianelli} and Hodge theoretic inputs as in \cite{LazarsfeldMartinI}, we show: 
\begin{Lthm}{\label{B}}
Let $C,D$ be very general curves of genus $g_C,g_D\ge 5$. Then
    \[\corrdeg(\Sym^2 C,\Sym^2 D)\ge (g_C-1)\cdot (g_D-1).\]
\end{Lthm}
Passeri in \cite{Passeri} developed a stable version of this correspondence degree for varieties of different dimensions. In the spirit of \cite[Theorem B]{{Passeri}}, we show:
\begin{Lthm}{\label{C}}
Let $C,D$ be very general curves of genus $g_C,g_D\ge 5$. Then
    \[\corrdeg(\Sym^2 C,\mathbb{P}^1\times D)\ge \gon(D) \cdot\min\left(\frac{3}{2}\gon(C), g_C-1\right).\]
\end{Lthm}

Note that a generic curve of genus $g_C$ has gonality $\left\lfloor\frac{g_C+3}{2}\right\rfloor$. So, for $g_C \geq 10, g_C\neq 11$, we have $\min\left(\frac{3}{2}\gon(C), g_C-1\right) = \frac{3}{2}\gon (C)$.\\

In the spirit of \cite[Theorem 1.2]{Bastianelli}, we compute the correspondence degree of symmetric squares of hyperelliptic curves under mild genericity hypotheses:
\begin{Lthm}{\label{D}}
Let $C,D$ be hyperelliptic curves of genus $g_C,g_D\ge 4$ such that
$$\textup{Hom}_{HS}\left((\wedge^2 H^1(C,\mathbb{Q}))_{\textup{tr}}, (\wedge^2 H^1(D,\mathbb{Q}))_{\textup{tr}}\right)=0.$$
Then
    \[\corrdeg(\Sym^2 C,\Sym^2 D)=16.\]
Moreover, the image in $\Sym^2C\times\Sym^2D$ of any minimal degree correspondence is the fiber product of the symmetric square of the gonal map with itself (up to composition with a birational map $\Sym^2\mathbb{P}^1=\mathbb{P}^2\dashrightarrow \mathbb{P}^2$). 
\end{Lthm}

\begin{remark}
The hypotheses of the previous theorem are satisfied if $(C,D)\in \mathcal{H}_{g_C}\times \mathcal{H}_{g_D}$ is very general, where $\mathcal{H}_g\subset \mathcal{M}_g$ denotes the hyperelliptic locus. Indeed, the Mumford-Tate group of a very general hyperelliptic curve (or $k$-gonal curve for that matter) is the full $GSp(2g)$, so that $H^2(\text{Sym}^2C,\mathbb{Q})=\bigwedge^2H^1(C,\mathbb{Q})$ is the sum of the simple Hodge structure $\left(\bigwedge^2H^1(C,\mathbb{Q})\right)_{\text{tr}}$ (its transcendental part) and $\mathbb{Q}(-1)$.
\end{remark}

\begin{Lthm}\label{corr.deg.thm}
Let $C$ be a very general curve of gonality $k\geq 3$ and genus $g>4k^2-2k+2$ and $Z$ a correspondence between $\Sym^2C$ and a smooth projective surface $Y$ with generically finite maps $a\colon Z\rightarrow \Sym^2 C$ and $b\colon Z\rightarrow Y$ satisfying 
$$\textup{Hom}_{\textup{HS}}(H^2(Y,\mathbb{Q})_{\textup{tr}},(\wedge^2H^1(C,\mathbb{Q}))_{\textup{tr}})=\textup{Hom}_{\textup{HS}}(H^1(Y,\mathbb{Q}),H^1(C,\mathbb{Q}))=0.$$ 
Then $\deg(b)\geq k^2$. Moreover, if $\deg(b)=k^2$, then either $Z$ is the preimage of a surface in $\mathbb{P}^2\times Y$, or $4|k$ and $8\deg(a)$ is divisible by $\binom{k}{k/2}^2$.
\end{Lthm}

\begin{remark}
Theorem \ref{corr.deg.thm} implies that $\textup{irr}(\Sym^2C)=k^2$ under the hypotheses of (1). However, it is worth noting that these hypotheses are more onerous than those in Theorem~\ref{A}.
\end{remark}

\begin{Lcor}\label{corrdeg}
Let $C$ and $D$ be very general $k_C$-gonal and $k_D$-gonal curves of genus $g_C>4k_C^2-2k_C+2$ and $g_D>4k_D^2-2k_D+2$, with $k_C$ and $k_D$ at least $3$. Let $\eta_C$ and $\eta_D$ be the gonal maps. Then
$$\textup{corr.deg}(\Sym^2 C, \Sym^2 D)=k_C^2k_D^2.$$
Moreover, if $k_C,k_D\neq 4$ or $k_C=4$ and $3\nmid k_D$ then correspondences achieving equality are given birationally by the fiber product $\Sym^2C\times_{\mathbb{P}^2}\Sym^2 D$ of the maps $\Sym^2\eta_C$ and $\Sym^2\eta_D$.
\end{Lcor}

Finally, Lazarsfeld and the second author \cite{LazarsfeldMartinII} introduced the notion of auto-correspondence degree of a variety $X$ as follows:
\[\autocorr(X)=\underset{Z\neq \Delta}{\min}\{\deg (a)\cdot \deg(b)\},\] 
where the minimum is taken over all correspondences $Z$ from $X$ to itself other than the diagonal $\Delta$. One sees that $\autocorr(X)=1$ if and only if its birational automorphism group $\mathrm{Bir}(X)$ is not trivial. For a variety $X$ with trivial $\mathrm{Bir}(X)$, $\autocorr(X)$ is in some sense a measure of how far $X$ is from having a non-trivial birational automorphism group.

It is expected that for ``most varieties" the equality $\text{autocorr}(X)=(\text{irr}(X)-1)^2$ holds, and the correspondences achieving this minimum come from a precise construction. Given a map $X\dashrightarrow \mathbb{P}^{\dim X}$, we write $X\times_{\mathbb{P}^{\dim X}}X$ for the closure of $U\times_{\mathbb{P}^{\dim X}}U$ in $X\times X$, where $U\subset X$ is the complement of the indeterminacy locus of the rational map. It is expected that auto-correspondences achieving the minimum degree are of the form $X\times_{\mathbb{P}^{\dim X}}X-\Delta_X$ for some rational map $X\dashrightarrow \mathbb{P}^{\dim X}$ of minimal degree. It is easy to see that the symmetric square of a curve $C$ satisfying $\text{irr}(\Sym^2 C)=\gon(C)^2$ is special from this point of view. Indeed, writing $\eta$ for the gonal map, the fiber product of the map of minimal degree $\Sym^2\eta$ with itself is the union of the small diagonal $\Delta_{\Sym^2C}$, the pseudo-diagonal
$$\delta_{\eta}:=\{(p+p',q+q'): \eta(p)+\eta(p')=\eta(q)+\eta(q'), |\{p,p'\}\cap\{q,q'\}|=1\},$$
and finally
$$\Gamma_{\eta}:= \{(p+p',q+q'): \eta(p)+\eta(p')=\eta(q)+\eta(q'), \{p,p'\}\cap\{q,q'\}=\emptyset\}.$$
These correspondences are symmetric and dominate each factor with degree $1$, $2(\gon(C)-1)$, and $\gon(C)^2-2\gon(C)+1$ respectively.

As mentioned above, $\Sym^2 C$ is a minimal surface of general type when $C$ is non-hyperelliptic. This implies that $\mathrm{Bir}(\Sym^2 C)=\mathrm{Aut}(\Sym^2 C)$. When $C$ is generic of genus at least $4$, we also have $\mathrm{Aut}(\Sym^2 C)=\mathrm{Aut}(C)$, which is trivial. The following is the analogue of Corollary \ref{corr.deg.thm} for the auto-correspondence degree. We show that if $C$ is a generic $k$-gonal curve of large genus then $\text{autocorr}(\Sym^2C)$ is achieved by $\delta_{\Sym^2C}$ and only by this correspondence.

\begin{Lthm}\label{autocorr}
Let $C$ be a very general $k$-gonal curve of genus $g>6k-2$ with $k\ge 3$ (so that, in particular, $\textup{End}_{\textup{HS}}\left(\left(\bigwedge^2 H^1(C,\mathbb{Z})\right)_{\textup{tr}}\right)\cong\mathbb{Z}$). Let $\eta$ be the $k$-gonal map. Then
$$\textup{autocorr}(\Sym^2 C)=4(k-1)^2$$
and correspondences achieving equality are birational to $\delta_{\eta}$.
\end{Lthm}

\textbf{The paper is organized as follows}: In Section~\ref{Preliminaries}, we review some results on correspondences with null trace and Brill--Noether theory  which we use in the remainder of the paper. In Section~\ref{Proof of Theorem A}, we prove Theorem~\ref{A}. In Section~\ref{Proof of TheoremBC}, prove Theorems~\ref{B} and \ref{C} . In Section~\ref{Proof of TheoremDE}, we prove Theorems~\ref{D} and \ref{corr.deg.thm} and Corollary \ref{corrdeg}. In Section~\ref{Proof of TheoremGH}, we prove Theorem \ref{autocorr}.

\section*{Acknowledgments} We wish to thank Nathan Chen for helpful discussions.

\section{Preliminaries}\label{Preliminaries}

\subsection{Correspondences with null trace}
Let $X$ and $Y$ be smooth complex projective algebraic varieties of dimension $n$ over $\C$.
\begin{definition}{\label{correspondence}} We call a smooth irreducible variety $Z$ of dimension $n$ a prime correspondence between $X$ and $Y$ if there is a morphism $u\colon Z\rightarrow X\times Y$ that is birational onto its image and such that the restrictions $a=\text{pr}_1\circ u$ and $b=\text{pr}_2\circ u$ of the two projections of $Z$ are dominant. This matches the definition of \cite{LazarsfeldMartinI,LazarsfeldMartinII}
\begin{equation}\label{corresp}\begin{tikzcd}
  & Z \arrow[ld, "a"'] \arrow[rd, "b"] &   \\
X &                                    & Y.
\end{tikzcd}\end{equation}
\end{definition}
Note that, since $u$ is birational onto its image, for a generic $y\in Y$, $b^{-1}(y)$ can be regarded as a subset of $X = X\times \{y\}$.

Given such a correspondence $Z$, Mumford \cite{Mumford} defined trace maps
\[Z_*^{n,0}=Tr_b\circ a^*\colon H^{n,0}(X)\to H^{n,0}(Y),\]
\[(Z^*)^{n,0}=Tr_a\circ b^*\colon H^{n,0}(Y)\rightarrow H^{n,0}(X).\]
For a general $y\in Y$, take $x\in b^{-1}(y)$. Then $da_x$ identifies $T_{(x,y)}Z$ with $T_xX$ and $db_x$ identifies $T_{(x,y)}Z$ with $T_yY$. Using these identifications, we have the explicit description
\begin{equation}\label{trace}Z_*^{n,0}(\omega)(y)=\sum_{x\in b^{-1}(y)}\omega(x).\end{equation}
We say $Z$ is a correspondence with null trace if $Z_*^{n,0}=0$. Given $y\in Y$ generic, we write $b^{-1}(y)$ for the support of the zero-cycle $Z_y$, which is the set-theoretic fiber of $Z$ at $y$ under the identification $X=X\times\{y\}$.

Recall the following definition.

\begin{definition} A finite subset $S=\{x_1,\ldots, x_d\}\subset X$ satisfies the Cayley--Bacharach condition with respect to a line bundle $L$ if a section $s\in H^0(L)$ vanishing at all but one point of $S$ vanishes at all of them.
\end{definition}

The following follows at once from \eqref{trace}.
\begin{prop}[{\cite[Prop 2.2]{LopezPirola}}{\cite[Prop. 4.2]{Bastianelli}}]\label{CB}
Let $X$ and $Y$ be smooth projective varieties of dimension $n$ and $Z$ a correspondence with null trace between $X$ and $Y$ with $\deg$ $b=d$. For $y\in Y$ generic, the set $b^{-1}(y)=\{x_1,\cdots, x_d\}$ satisfies the Cayley-Bacharach condition with respect to $K_X$.
\end{prop}

Note that \cite{LopezPirola,Bastianelli} work with correspondences with null trace, but the argument works just as well for a cycle $Z=\sum_{j=1}^mZ_j\in Z^n(X\times Y)$ with null trace, all of whose irreducible components dominate $X$. In this case, by $b^{-1}(y)$ for $y\in Y$ generic, we mean the union of the supports of the cycles $Z_{j,y}$. When $X=\Sym^2C$, the Cayley--Bacharach condition with respect to $K_{\Sym^2C}$ has a concrete interpretation in terms of the linear spaces spanned by points of $b^{-1}(y)$.

\begin{definition}[Definition 3.6 of \cite{Bastianelli}
]
We say that a collection $\ell_1,\ldots, \ell_d\subset \mathbb{P}^n$ of $(k-1)$-planes is in \emph{special position with respect to} $(n-k)$-planes if an $(n-k)$-plane incident to all but one of the $\ell_i$ is incident to all of them.
\end{definition}

For a smooth projective curve $C$ of genus $\geq 2$, we denote by $\varphi_{K_C}\colon C\rightarrow \mathbb{P}^{g-1}$ the canonical morphism.

\begin{thm}[Proof of Theorem 4.3 in \cite{Bastianelli}]\label{lines}
Let $C$ be a smooth projective curve of genus $g\ge 2$, $Y$ a smooth projective surface, and $Z=\sum_{j=1}^mn_jZ_j\in Z^2(\Sym^2C\times Y)$ a cycle with null trace between $\Sym^2 C$ and $Y$, all of whose irreducible components dominate $\Sym^2C$. For $y\in Y$ generic, write $\bigcup_{j=1}^m \textup{supp}(Z_{j,y})=\{P_1,\ldots, P_d\}$, with $P_i=p_i+q_i$, and let $\ell_i$ be the span of $\phi_{K_C}(p_i), \phi_{K_C}(q_i)$. Then the lines $\ell_i$ are in special position with respect to $(g-3)$-planes in $|K_C|^*$.
\end{thm}

\begin{thm}[{\cite[Theorem 4.3]{Bastianelli}}]\label{span} Let $C,Y,Z,y,P_i$ be as in the previous theorem. Then the linear span of the set $\{\varphi_{K_C}(p_{i}), \varphi_{K_C}(q_{i}), 1\leq i\leq d\}\in \mathbb{P}^{g-1}$ has dimension at most $d-1$.
\end{thm}

\begin{definition}
When $X=\Sym^2 C$ and $b^{-1}(y)=\{P_1,\ldots , P_d\}$ with $P_i=p_{i}+q_{i}\in \text{Sym}^2C$, we call $\Sigma_y:=\sum_i(p_i+q_i)$ the total divisor associated to $y$ and $\sigma_y=\text{supp}(\Sigma_y)$ the total support.
\end{definition}

\subsection{Multiplicity bounds}

\begin{lem}[{\cite[Lemmas 6.8,6.9,6.10]{Bastianelli}}]\label{Bast}Consider a curve $C$, a smooth projective surface $Y$, and a dominant rational map $F:\Sym^2C\dashrightarrow \mathbb{P}^2$.
\begin{itemize}
    \item There exists an integer $1\le a_F\le d$ such that, for a generic point $y\in \mathbb{P}^2$, we have $mult_{p_i}(\Sigma_y)=a_F$ for any $i=1,\cdots, 2d$. In particular, the divisor $\Sigma_y$ has the form $a_F(q_1+\cdots+q_s)$, where the $q_j$'s are distinct. 
    \item $h^0(q_1+\cdots+q_s)\geq 3$.
    \item Suppose $C$ is non-hyperelliptic of genus $g\ge 5$ and $d<g-1$. Then,  $a_F > 1$. 
\end{itemize}
\end{lem}
We show the following improvement of the third bulletpoint in Lemma \ref{Bast}.
\begin{lem}{\label{izadi}}
    Let $C$ be a smooth projective curve and $F: \Sym^2C\dashrightarrow \mathbb{P}^2$ a dominant rational map. If $a_F=2$, there exists an involution $\sigma\colon C\rightarrow C$ with quotient $D=C/\sigma$ such that $F$ factors through $\Sym^2C\longrightarrow \Sym^2 D$. In particular, with the notation of Lemma \ref{Bast}, all the divisors $q_1+\cdots+q_s$ are $\sigma$-invariant, hence are pulled back from $D$.
\end{lem}
\begin{proof}
   Suppose that for generic $y\in \mathbb{P}^2$, we have $\Sigma_y=2(q_1+q_2+\cdots+q_s)$, where the $q_i$ are distinct. For $F^{-1}(y)=\{P_1=p_1+p_2,\cdots,P_d=p_{2d-1}+p_{2d}\}\subset \Sym^2 C$, we can assume that none of $P_i$'s are on the diagonal $\Delta=\{p+p|p\in C\}\subset \Sym^2 C$, as $\Delta$ does not dominate $\mathbb{P}^2$ under $F$. Now, a moment of thought will convince the reader that there is an open subset $U\subset \mathbb{P}^2$ such that, for $y\in U$,  up to reordering, we have that $F^{-1}(y)$ is the union of 
    \[\{P_1=q_1+q_2,P_2=q_2+q_3,\cdots, P_{d_1}=q_{d_1}+q_1\},\]
    \[\{P_{d_1+1}=q_{d_1+1}+q_{d_1+2},\cdots,P_{d_1+d_2}=q_{d_1+d_2}+q_{d_1+1}\},
    \]
    \begin{equation}
        \vdots\label{fiber}
    \end{equation}
    \[\{P_{d_1+\cdots+d_{k-1}+1}=q_{d_1+\cdots+d_{k-1}+1}+q_{d_1+\cdots+d_{k-1}+2},\cdots,P_{d}=q_{d}+q_{d_1+\cdots+d_{k-1}+1}\},\]
    where $d_1+d_2+\cdots+d_k=d$ and $d_i\ge 3$ as the $P_i$ are distinct.

    The indeterminacy locus of $F\colon \Sym^2 C\dashrightarrow \mathbb{P}^2$ has codimension $\geq 2$, hence is finite. Also, since $F$ is dominant, the number of contracted curves under $F$ is also finite. Hence, for generic $p\in C$, $p+C\subset \Sym^2 C$ lies in the domain of $F$ and the generic point of its image under $F$ lie in $U$.

    For $p+q$ such that $F(p+q)\in U$, we define $\alpha_p(q)\in C$ to be the unique point such that $F(p+q)=F(p+\alpha_p(q))$ (see (\ref{fiber})). Since generic points of the image of $p+C$ under $F$ lie in $U$, $\alpha_p\colon C\dashrightarrow C$ is a birational involution of $C$. Since $C$ is smooth and projective, this map extends uniquely to an involution of $C$. This enables us to construct a rational map $C\dashrightarrow \operatorname{Aut}(C)\backslash \{Id\}$ given by $p\mapsto \alpha_p$.

    Now, since $C$ has genus at least 2, the group $\operatorname{Aut}(C)$ is finite. This rational map is therefore constant. Let $\sigma$ be its image so that $\alpha_p$ agrees with $\sigma$ for all $p$.

    Now we show that the $d_i$ in (\ref{fiber}) are equal to $4$. By symmetry is suffices to deal with $d_1$. If $d_1=3$,
    \[q_{3}=\alpha_{q_1}(q_2)=\sigma (q_2) = \alpha_{q_3}(q_2)=q_1,\]
    contradicting the fact that the $q_j's$ are distinct. If $d_1\ge 4$, we have 
    \[q_{d_1}=\alpha_{q_1}(q_2)=\alpha_{q_3}(q_2)=q_4,\]
    so we have $d_1=4$.

    So we deduce that
    \[F^{-1}(y)=\{P_i=q_i+q_{i+1},P_{i+1}=q_{i+1}+q_{i+2},P_{i+2}=q_{i+2}+q_{i+3},P_{i+3}=q_{i+3}+q_i| 1\le i\le d-3\}.\]
    Furthermore, for all $i$, by the definition of $\sigma$, we have $q_{i+2}=\sigma(q_i)$. Therefore 
    \[F^{-1}(y)=\{P_i=q_i+q_{i+1},P_{i+1}=q_{i+1}+\sigma(q_i),P_{i+2}=\sigma(q_i)+\sigma(q_{i+1}),P_{i+3}=\sigma(q_{i+1})+q_i|1\le i\le d-3\}.\]
    It follows that the map $F$ factors through $\Sym^2 D$ and that the divisors $q_1+\cdots+q_s$ are inverse images of divisors on $D$.
\end{proof}

\subsection{Galois argument and Castelnuovo--Severi}

The following easy Galois argument will be useful for proving factorizations of rational maps. A weaker statement appeared in \cite[Lemma 1.3]{ChenMartin}.

\begin{prop}\label{factor}
Let $X$ and $Y$ be irreducible varieties of the same dimension and
$$\varphi,\psi: X\dashrightarrow Y$$
dominant rational maps such that, for $x\in X$ general, $|\varphi^{-1}(\varphi(x))\cap\psi^{-1}(\psi(x))|\geq 2$. Then there is a dominant rational map $\eta: X \dashrightarrow W$ which is not birational and such that both $\varphi$ and $\psi$ factor through $\eta$.
\end{prop}
\begin{proof}
Let $U\subset X$ be an open set where $\varphi$ and $\psi$ are defined and finite and consider 
$$U\times_\varphi U,\; U\times_\psi U\subset U\times U.$$
By hypothesis these two varieties share more irreducible components than merely the diagonal. Let $Z$ be the union of their common irreducible components. Then, by definition, $Z$ contains the diagonal and, given $(x,y),(y,z)\in Z$, then $(y,x),(x,z)\in Z$. It follows that $Z$ is the graph of an algebraic equivalence relation, and, therefore, there is an open set $U'\subset U$ and a quasi-finite morphism $\eta: U'\longrightarrow W$ such that $Z$ has the same closure as $U'\times_W U'$ in $X\times X$. In particular $\eta$ is not birational. We claim $\phi$ and $\psi$ both factor through $\eta$. This is clear since given $(x,y)\in U'\times U'$ such that $\eta(x)=\eta(y)$ then $(x,y)\in Z\cap (U'\times U')$, so that $\phi(x)=\phi(y)$ and $\psi(x)=\psi(y)$.
\end{proof}

\begin{thm}[Castelnuovo-Severi Inequality {\cite[VIII, Exercise C-1]{GAC}}]\label{Castelnuovo}
    Let $C, B_1, B_2$ be curves of respective genera $g,g_1,g_2$. Assume that 
    \[\phi_i\colon C\rightarrow B_i,\qquad i=1,2\]
    is a $d_i$-sheeted mapping such that 
    \[\phi :=\phi_1\times \phi_2\colon C\rightarrow B_1\times B_2\]
    is birational to its image. Then, we have 
    \[g\le (d_1-1)(d_2-1)+d_1g_1+d_2g_2.\]
\end{thm}

\subsection{Inputs from Hurwitz--Brill--Noether theory}

\begin{thm}[Brill-Noether Theorem for Trigonal and Bi-elliptic Curves {\cite[IV, Exercise D]{GAC}}]\label{mumford}
Under the condition $W^r_d(C)\neq \varnothing\colon$
    \begin{enumerate}
        \item If $C$ is trigonal and $d\le g-2$, then $\dim W^r_d(C)=d-3r$.
        \item If $C$ is bi-elliptic and $d\le g-2$, then $\dim W^r_d(C)=d-2r-1$.
    \end{enumerate}
\end{thm}

Finally, in order to obtain statements about Brill--Noether general $k$-gonal curves we will need to understand special linear series on general $k$-gonal curves. This is made possible by the work of Larson from \cite{Hannah}, from which we extract the following:
\begin{prop}\label{Larson}
    Let $g,d,k$ be positive integers satisfying $g>2d-2k+2$ (resp., $g>2d-3k+2$), and $C$ a genus $g$ curve which is Brill--Noether general in the $k$-gonal locus. The mobile part of a $g^1_d$ (resp., $g^2_d$) on $C$ factors through the $k$-gonal map.
\end{prop}
\begin{proof}
    This is a simple application of Theorem 1.2 of \cite{Hannah} and we use the same notation. Write $f$ for the $k$-gonal
    map and $H:=f^*\mathcal{O}_{\mathbb{P}^1}(1)$. If the $g^1_d$ (resp. $g^2_d$) is contained in a complete linear system $|H|$ with splitting type $(e_1,\ldots, e_k)$, where $e_1\leq \ldots \leq e_k$ and $\sum e_i= d-g-k+1$, then $$u(e_1,\ldots , e_k):=\sum_{i<j} \text{max}(0,e_j-e_i-1)\leq g.$$
    If only $e_k$ is non-negative, then $L=H^{e_k}\otimes L'$ and $h^0(L)=e_k+1$, so that the mobile part of the $g^1_d$ (resp. the $g^2_d$) factors through the $k$-gonal map. We can therefore assume that $e_k,e_{k-1}\geq 0$. For splitting types with $r\geq 1$ (resp. $r\geq 2$), the value of $u$ is minimized for $(e_1,\ldots, e_{k-2}, 0, 0)$ (resp. $(e_1,\ldots, e_{k-2}, 0, 1)$), where $(e_1,\ldots, e_{k-2})$ is balanced and $\sum_{i=1}^{k-2}e_i=d-g-k+1$ (resp. 
    $\sum_{i=1}^{k-2}e_i=d-g-k$), which is to say
    $$(e_1,\ldots, e_k)=(\lfloor(d-g-k+1)/(k-2)\rfloor, \lfloor(d-g-k+1)/(k-2)\rfloor,\ldots,  \lceil(d-g-k+1)/(k-2)\rceil, 0, 0).$$
    (resp. $(e_1,\ldots, e_k)=(\lfloor(d-g-k)/(k-2)\rfloor, \lfloor(d-g-k)/(k-2)\rfloor,\ldots,  \lceil(d-g-k)/(k-2)\rceil, 0, 1).)$ It follows that we have
    $$u(e_1,\ldots, e_k)\geq -2(d-g-k+1)=2g-2d+2k-2$$
    (resp. $u(e_1,\ldots, e_k)\geq -2(d-g-k)+(k-2)=2g-2d+3k-2))$ and therefore that $g\leq 2d-2k+2$ (resp. $g\leq 2d-3k+2$).
\end{proof}

\begin{remark}
    If $C$ is a general $k$-gonal curve, then, given a $g^1_d$ that does not factor through the $g^1_k$, Theorem \ref{Castelnuovo} gives $g\leq kd-k-d+1$, which is greater than the bound in Proposition \ref{Larson}. Such strengthenings of Theorem \ref{Castelnuovo} have appeared in the literature prior to \cite{Hannah}, for example in \cite{Kim}.
\end{remark}

\section{Proof of Theorem~\ref{A}}\label{Proof of Theorem A}
\subsection{Proof of (1)} Let $C$ be a trigonal curve of genus $g_C\ge 5$. Then, the $g^1_3$ induces a map of degree $9$ from $\Sym^2 C$ to $\mathbb{P}^2=\Sym^2 \mathbb{P}^1$. So $d\coloneq \irr(\Sym^2 C)\leq 9$. Assume $d<\min\{9,g_C-1\}$. By Lemma~\ref{Bast}, we know that, for $y\in \mathbb{P}^2$ generic, $\Sigma_y=a_F(q_1+\cdots+q_s)$, where $h^0(q_1+\cdots+q_s)\geq 3$ and $a_F\ge 2$.
    
    We first assume $a_F=2$. By Lemma~\ref{izadi}, $d$ is divisible by $4$ so we have $d=4$ or $8$.\\
    Assume first that $d=4$. Then $\Sym^2 D$ is rational, which implies that so is $D=C/\sigma$. Hence $C$ is hyperelliptic. Using the two maps of degree $3$ and $2$ from $C$ to $\P^1$, we obtain from Theorem \ref{Castelnuovo} that $g_C\leq 2$ which we have excluded.
    
    Now suppose $d=8$. Since $d=8$, the surface $\Sym^2 D$ is not rational. Therefore $\irr(\Sym^2 D)=2$. By \cite[Theorem 1.2 and 1.4]{{Bastianelli}}, $D$ must be elliptic. Then, using the map $C\ra D$ and the map $C\ra \P^1$ of degree $3$, by Theorem~\ref{Castelnuovo}, we have $g_C\le (3-1)(2-1)+3\cdot0+2\cdot 1=4$, which we also have excluded.
    
    Therefore $a_F\ge 3$. If $d<9$, we have $s=\deg (q_1+\cdots+q_s)=\frac{2d}{a_F}\le \frac{2d}{3}\le \frac{2\times 8}{3}<6$. Since $\dim |q_1+\cdots+q_s|\ge 2$, this contradicts Theorem~\ref{mumford} because $\dim W^r_s(C)=s-3\cdot r<6-3\cdot 2=0$.
    
    Finally, if $d=9$ and $g\geq 11$ then $a_F|2d=18$ and $a_F>1$. We cannot have $a_F=2$ since a degree $9$ map cannot factor through a degree $4$ map $\text{Sym}^2C\longrightarrow \text{Sym}^2D$. If $a_F>3$ then $2d/a_F < 5$, which gives a $g^2_4$, which is not possible since $C$ is non hyperelliptic of genus at least $5$. We are therefore reduced to the case $a_F=3$ and $2d/a_F=6$. The curve $C$ therefore has a $g^2_6$. Suppose that the map associated to this $g^2_6$ is birational onto its image $C'\subset \mathbb{P}^2$. Then the fiber of the degree $9$ map $F$ containing a generic $p_1+p_2\in \text{Sym}^2C'$ is contained in the fiber of the degree $15$ map
    \begin{align*}\text{Sym}^2C' & \dashrightarrow \;\;\;\;\;(\mathbb{P}^2)^*\\
    p_1+p_2&\mapsto\text{span}(p_1,p_2).\end{align*}
    Since $9$ does not divide $15$ this violates the irreducibility of $\text{Sym}^2C'$. If the $g^2_6$ gives a double cover $\phi: C\longrightarrow C'$ onto a plane cubic then the fiber of $F$ containing a generic $p_1+p_2$ must be contained in the set $\{q_1+q_2: \phi(q_1)\neq \phi(q_2), \phi(q_1),\phi(q_2)\in \text{span}(\phi(p_1),\phi(p_2))\}$, the fiber of the following map containing $p_1+p_2$:
    \begin{align*}\text{Sym}^2C &\dashrightarrow \;\;\;\;\;\;\;\;(\mathbb{P}^2)^*\\
    p_1+p_2&\mapsto\text{span}(\phi(p_1),\phi(p_2)).\end{align*}
    This map has degree $12$, so again this violates irreducibility of $\text{Sym}^2 C$. We conclude that the only possibility is for the $g^2_6$ to be of the form $|2H|$, where $|H|$ gives the unique trigonal map of $C$, namely it gives a triple cover $\phi: C \longrightarrow C'$ of a smooth plane conic. In this case the fiber of $F$ containing a generic $p_1+p_2\in \text{Sym}^2C$ is contained in the fiber of the degree 9 map $p_1+p_2\mapsto \text{span}(\phi(p_1),\phi(p_2))$ as above. It must therefore agree with this map, which establishes part (1) of Theorem~\ref{A}.

    \subsection{Proof of (2)} Let $C\rightarrow E$ be a degree $2$ map to an elliptic curve $E$. Then we have the degree $4$ map $\Sym^2C\rightarrow \Sym^2E$. By Abel's theorem, $\Sym^2 E$ is birational to $E\times \mathbb{P}^1$. Since $\irr(E\times \mathbb{P}^1)=2$, we have a degree $8$ rational map $\Sym^2 C\dashrightarrow \mathbb{P}^2$.
    
    Now, suppose we have a map $F\colon \Sym^2 C\dashrightarrow \mathbb{P}^2$ with $d=\deg F<\min\{g_C-1,8\}$. By Lemma~\ref{Bast}, we know that for $y\in \mathbb{P}^2$ generic, $\Sigma_y=a_F(q_1+\cdots+q_s)$ where $h^0(q_1+\cdots+q_s)\geq 3$ and $a_F\ge 2$.
    
    Suppose $a_F=2$. Then, by Theorem \ref{izadi}, $d$ is divisible by $4$, hence $d=4$. This implies that $D$ is rational. Therefore $C$ is hyperelliptic. By Theorem~\ref{Castelnuovo}, we have $g_C\le (2-1)(2-1)+2\cdot 0+2\cdot1=3$, contradicting our hypotheses. So $a_F\ge 3$ and $s=\deg (q_1+\cdots+q_s)=\frac{2d}{a_F}\le \frac{2d}{3}\le \frac{2\times 7}{3}<5$. Since $h^0(q_1+\cdots+q_s)\ge 3$, this contradicts Theorem~\ref{mumford} because $\dim W^r_s(C)=s-2\cdot r-1<5-4-1=0$.
    
    Next, if $d=8$ and $g\geq 10$ we must have $a_F|2d=16$ and $a_F>1$. If $a_F=2$ then we have a double cover $C\rightarrow D$ such that $F$ factors through $\text{Sym}^2C\longrightarrow \text{Sym}^2D$. Again by \cite[Theorem 1.2 and 1.4]{{Bastianelli}}, $D$ must be elliptic. Moreover the map $C\rightarrow D$ must coincide (up to automorphisms of $D$) with $C\rightarrow E$ by Theorem \ref{Castelnuovo}.

\subsection{Proof of (3)}
\begin{proof}
Consider an integer $k\geq 4$ and a curve $C$ of genus $g>\max(\frac{4}{3}(k^2-1)-3k+2,k^2)$ which is $k$-gonal and very general within the $k$-gonal locus. Given a dominant rational map $F: \text{Sym}^2C\dashrightarrow \mathbb{P}^2$ of degree $d$ we aim to show $d\geq k^2$. Suppose $d<k^2$, so that $d$ is less than $g-1$. By Lemma~\ref{Bast}, we know that, for $y\in \mathbb{P}^2$ generic, $\Sigma_y=a_F(q_1+\cdots+q_s)$ where $h^0(q_1+\cdots+q_s)\geq 3$ and $a_F\ge 2$. Now, if $a_F$ were equal to $2$, Lemma~\ref{izadi} would imply that $C$ admits an non-trivial involution, contradicting the genericity of $C$ in the $k$-gonal locus, so that $a_F\ge 3$. Also, note that we must have $a_F<k$ or else $C$ has a $g^1_d$ with $d<k$, contradicting Proposition~\ref{Larson}.

We may therefore assume that $3\le a_F<k$. This gives us that $s\le \frac{2d}{3}$. By Prop~\ref{Larson}, since 
\[g>\frac{4}{3}(k^2-1)-3k+2\ge \frac{4}{3}d-3k+2\geq 2s-3k+2,\]
it follows that the set $\{q_1,\ldots, q_s\}$ is naturally partitioned into sets of size $k$ which are supports of elements of $|H|$, the $k$-gonal linear series on $C$. After reordering we can assume that this partition is 
$$S_1=\{q_1,\ldots, q_k\},S_2=\{q_{k+1},\ldots, q_{2k}\},\ldots, S_{m}=\{q_{(m-1)k+1}, \ldots, q_{mk}\}.$$
The elements of the fiber $F^{-1}(y)$ are all of the form $q+q'$ with $q$ and $q'$ in distinct $S_i$. This is because the $F^{-1}(y)$ only contains generic points of $\text{Sym}^2 C$ and points of the form $q_i+q_j$ with $q_i$ and $q_j$ in the same fiber of the $k$-gonal maps are not general. We deduce that there are $S_i$ and $S_j$ with $i\neq j$ such that at least two elements of $F^{-1}(y)$ are of the form $p+p'$ with $p\in S_i$ and $p'\in S_j$. Indeed, for each element $q_i$, $1\leq i\leq k$, there is a $q_i'$ such that $q_i+q_i'\in F^{-1}(y)$. Since $m=2d/(a_Fk)\leq 2d/(3k)<k$, two of the $q_i'$ must belong to the same $S_j$.

Let $\varphi: \text{Sym}^2C\dashrightarrow \text{Sym}^2\mathbb{P}^1\cong \mathbb{P}^2$ be the rational map coming from the gonal map of $C$. Then $\varphi$ and $F$ have the property that the fibers of the two maps containing a general point $p_1+p_2\in \text{Sym}^2 C$ share more than one point. By Proposition \ref{factor} this implies that the two maps must factor through a common non-birational map.

To complete the proof it suffices to show that the map $\varphi: \text{Sym}^2C\dashrightarrow \text{Sym}^2\mathbb{P}^1\cong \mathbb{P}^2$ cannot factor non-trivially provided the $k$-gonal map $\eta: C\longrightarrow \mathbb{P}^1$ has $2$-transitive monodromy $M\subset S_k$. Using the same notation as above for the fiber $\varphi^{-1}(y)=\varphi^{-1}(t+t')$, we have $s=2k$ and $\{q_1,\ldots, q_s\}$ is naturally partitioned as the union of $\eta^{-1}(t)=\{q_1,\ldots, q_k\}$ and $\eta^{-1}(t')=\{q_1',\ldots, q_k'\}$. We have $\varphi^{-1}(t+t')=\{q_i+q_j': 1\leq i,j\leq k\}$. A non-trivial factorization of $\varphi$ would give a partition of $\varphi^{-1}(t+t')$ compatible with monodromy. First observe that the monodromy of $\varphi$ is $M^2$. Indeed, if $B\subset \mathbb{P}^1$ is the branch locus of $\eta$, given $(\gamma_1,\gamma_2)\in \pi_1(\mathbb{P}^1\setminus B, t)\times \pi_1(\mathbb{P}^1\setminus B, t')$, we can find a path based at $t+t'$ in $\text{Sym}^2\mathbb{P}^1$ avoiding the diagonal as well as all $p+q$ with $p$ or $q$ in $B$ such that the path in $\mathbb{P}^1$ traced out by tracking $t$ is homologous to $\gamma_1$ and that traced out by tracking $t'$ is homologous to $\gamma_2$. The corresponding monodromy will be $(\rho(\gamma_1),\rho'(\gamma_2))$, where $\rho: \pi_1(\mathbb{P}^1\setminus B, t)\longrightarrow S_{\eta^{-1}(t)}$ is the monodromy representation, and similarly for $\rho'$.

Next, we show that any set of this partition contains elements $q_i+q_j'$ and $q_{l}+q_{n}'$ with $i\neq l$ and $j\neq n$. Suppose not, then, without loss of generality, we have elements $q_i+q_j'$ and $q_i+q_n'$ in some subset, with $j\neq n$. Acting by elements of the monodromy of the form $(g,h)\in M^2$, where $g$ fixes $i$ and $h$ fixes $j$, the invariance under monodromy implies that the set contains all elements of the form $q_i+q_n'$ for $1\leq n\leq k$. This cannot exhaust the subset since then $\varphi$ would factor through $C \times \P^1$. So we have an element $q_{l}+q_n'$ with $l\neq i$ in the subset. The same monodromy argument shows that we have one such that $n\neq j$. Since $S_k\times S_k$ is a subgroup of the monodromy group, we see that our subset of the partition contains $q_{l}+q_n'$ for all $l\neq i$ and $n\neq j$. This is a set of size $(k-1)^2$, so together with $q_i+q_j'$ the sets in our partition each have size at least $(k-1)^2+1$. Since the degree of the factorization is at least $2$, we have at least $2((k-1)^2+1)$ elements in a fiber of $\varphi$. However, $2((k-1)^2+1)>k^2$ as soon as $k\geq 3$, so we have a contradiction.
\end{proof}

\section{Proof of Theorems~\ref{B} and ~\ref{C}}\label{Proof of TheoremBC}


\begin{proof}[Proof of Theorem~\ref{B}]
If $(C,D)$ is a very general element of $\mathcal{M}_{g_C}\times \mathcal{M}_{g_D}$, then 
\[\mathrm{Hom}_{\text{HS}}(H^1(C,\mathbb{Z}),H^1(D,\mathbb{Z}))=0\]
and
\[\mathrm{Hom}_{\text{HS}}(H^1(D,\mathbb{Z}),H^1(C,\mathbb{Z}))=0.\]
Let $Z$ be a correspondence between $\Sym^2C$ and $\Sym^2 D$: 
\begin{equation}\begin{tikzcd}\label{diag}
  & Z \arrow[ld, "a"'] \arrow[rd, "b"] &   \\
\Sym^2 C &                                    & \Sym^2 D.
\end{tikzcd}\end{equation}
such that $\deg(b)=d<g_C-1$. Note that the main use of the assumption $d < g_C -1$ is in the use of Clifford's Theorem below.

For generic $y\in \Sym^2 D$, we have $b^{-1}(y)=\{P_1,\cdots,P_d\}$ where $P_i=p_{2i-1}+p_{2i}\in \Sym^2 C$. Consider the degree $2d$ divisor $\Sigma_y=\sum^d_{i=1}P_i=\sum^{2d}_{i=1}p_i=\sum^s_{j=1}n_jq_j$ on $C$ where $n_j=\mathrm{mult}_{q_j}(\Sigma_y)$ and the $q_j$ are distinct.\\
If the fiber product $\tZ := C^2 \times_{\Sym^2C} Z$ is irreducible, then a monodromy argument as in the proof of Lemma 6.8 in \cite{Bastianelli} shows that $n_i = n_j$ for all $i,j$. If the fiber product $\tZ$ is reducible, then it is the union of two copies of $Z$ because the map $C^2 \ra \Sym^2C$ has degree $2$. In this case, a similar monodromy argument shows that the set $\{n_1, \dots, n_s\}$ has at most two elements.

Therefore, when $\tZ$ is irreducible, we have $\Sigma_y = n \sum_{j=1}^s q_j$ with $sn=2d$ and, when $\tZ$ is reducible, we have $\Sigma_y = n_1\sum_{j=1}^{s} q_j + n_2 \sum_{j=s+1}^{s+s'} q_j$ with $sn_1 = s'n_2 =d$.

Since the first case is the instance $n_1= n_2$ of the second case, we will assume $\Sigma_y = n_1\sum_{j=1}^{s} q_j + n_2 \sum_{j=s+1}^{s+s'} q_j$ with $sn_1 = s'n_2 =d$.

Suppose $n_1=n_2=1$. In particular, the $p_i$ are distinct. By assumption, we have that
\[Z^{2,0}_*\colon H^{2,0}(\Sym^2C)\rightarrow H^{2,0}(\Sym^2 D)\]
is the zero map, so we have $\dim \overline{(\Sigma_y)_{\text{red}}}\le d-1$  by Theorem~\ref{span}. By the Geometric Riemann Roch Theorem, we have $\dim |\Sigma_y|=\deg D-1-\dim \overline{(\Sigma_y)_{\text{red}}}\ge 2d-1-(d-1)=d=\frac{\deg \Sigma_y}{2}$. Since $0<2d<2g_C-2$, we have a contradiction to Clifford's theorem.\\

If $n_1= n_2 =2$, then an argument as in the proof of Lemma \ref{izadi} shows that $C$ has an involution which is not possible since $C$ is generic.

We therefore have either $\Sigma_y = n \sum_{j=1}^s q_j$ with $n\geq 3$ and $sn=2d$, or $\Sigma_y = n_1\sum_{j=1}^{s} q_j + n_2 \sum_{j=s+1}^{s+s'} q_j$ with, say, $n_1>1$ and $sn_1 = s'n_2 =d$. In the first case, we have $s \leq \frac{2d}{3}$ and, in the second case, we have $s\leq \frac{d}{2}$. So, in both cases, $s\leq \frac{2d}{3}$.

Since $n$ or $n_1$ is generically constant, this enables us to define a map 
\[\mu\colon \Sym^2 D\dashrightarrow \Sym^s C, \quad y\mapsto q_1+\cdots+q_s.\]
First note that $\mu$ cannot be constant since otherwise the image of $\tZ$ or one of the two components of $\tZ$ (when $\tZ$ is reducible) by one of the projections to $C$ will be finite.

Next, assume that the image of $\mu$ is a curve. A generic fiber of $\mu$ will not be contracted under the Abel-Jacobi map $u\colon\Sym^2D\rightarrow \Jac(D)$ because otherwise the image of $\Sym^2 D$ by $u$ would be a curve. In particular, any sufficiently generic fiber of $\mu$ has a component whose normalization is an irreducible smooth curve $C'$ mapping birationally to $\Sym^2 D$ such that $\mu(C')$ is a point and $C'$ is not contracted by $u$. So the induced map $\Jac(C')\rightarrow \Jac(D)$ is non-constant.

Let $q_1+\cdots+q_s\in \Sym^s C$ be the image of $C'$ by $\mu$ and $y$ a generic point of $C'$. Then there exists $i$ and $r_i\in C$ such that $P_i = r_i + q_1\in C + q_1\subset \Sym^2C$ where we put $b^{-1}(y):=\{P_1,\cdots, P_d\}\subset \Sym^2 C$. As $y$ varies in $C'$, the point $r_i$ varies in $C$: otherwise, as before, the images of generic fibers of $\mu$ by one of the projections to $C$ are finite and, since these fibers trace all of $\Sym^2D$ and $Z\twoheadrightarrow \Sym^2D$, the map $Z\ra \Sym^2 C$ is not surjective. So, the points $r_i$ trace all of $C$ and we have a surjective map $C\rightarrow C'$ whose induced map $\Jac(C)\rightarrow \Jac(C')$ is also surjective. Composing this with the non-constant map $\Jac(C')\rightarrow \Jac(D)$, we obtain a non-constant map $\Jac(C)\rightarrow \Jac(D)$ which contradicts our assumption of Hodge independence of $C$ and $D$. 

Therefore, the image of
\[\mu\colon \Sym^2 D\dashrightarrow \Sym^s C, \quad y\longmapsto q_1+\cdots+q_s\]
is two-dimensional. Resolving the indeterminacies of $\mu$ will produce a smooth surface $R$ with $\Alb (R) \cong \Alb (\Sym^2 D)$ and a morphism $R \ra \Sym^s C$, generically finite onto its image. Since $\Alb (R) \cong \Alb (\Sym^2 D) \cong \Jac (D)$ and $\Alb (\Sym^s C)\cong \Jac (C)$, $\mu$ induces a morphism $\mu_* : \Jac (D) \ra \Jac (C)$. Since $C$ and $D$ are Hodge independent, $\mu_*$ is constant.
Therefore, since the image of $\mu$ is two-dimensional, as $y\in \Sym^2 D$ varies, we obtain a complete linear system $|q_1+\cdots+q_s|\subset \Sym^s C$ whose dimension $r$ is at least $2$.

By the Brill-Noether theorem for generic curves, we have $\rho(g_C,2,s)=g_C-(2+1)(g_C-s+2)=3s-2g_C-6\ge 0$ which implies $s\ge \frac{2}{3}g_C+2$. Since $s\leq \frac{2d}{3}$, we obtain $d \geq g_C +3$. This contradicts $d<g_C-1$. Therefore, we have $\deg(b)\ge g_C-1$. By symmetry, we may conclude that $\corrdeg(\Sym^2 C,\Sym^2 D)\ge (g_C-1)\cdot (g_D-1)$.
\end{proof}
\begin{proof}[Proof of Theorem~\ref{C}]
The beginning of the argument is very similar to that of the proof of Theorem~\ref{B}.

We consider \[\begin{tikzcd}
  & Z \arrow[ld, "a"'] \arrow[rd, "b"] &   \\
\Sym^2 C &                                    & \mathbb{P}^1\times D
\end{tikzcd}\]
where $\deg (b)=d<\min\left(\frac{3}{2}\gon(C), g_C -1\right)$. For generic $y\in \mathbb{P}^1\times D$, we have $b^{-1}(y)=\{P_1,\cdots,P_d\}$ where $P_i=p_{2i-1}+p_{2i}\in \Sym^2 C$. Consider a degree $2d$ divisor $\Sigma_y=\sum^d_{i=1}P_i=\sum^{2d}_{i=1}p_i=\sum^m_{j=1}n_jq_j$ on $C$ where $n_j=\mathrm{mult}_{q_j}(\Sigma_y)$ and the $q_j$ are distinct.

As in the proof of Theorem \ref{B}, we either have
\begin{enumerate}
\item $\Sigma_y = n \sum_{j=1}^s q_j$ with $sn=2d$, when the fiber product $\tZ := Z \times_{\Sym^2 C} C^2$ is irreducible, or,
\item $\Sigma_y = n_1\sum_{j=1}^{s} q_j + n_2 \sum_{j=s+1}^{s+s'} q_j$ with $sn_1 = s'n_2 =d$, when $\tZ$ is reducible.
\end{enumerate}
Therefore, as in loc. cit., we write $\Sigma_y = n_1\sum_{j=1}^{s} q_j + n_2 \sum_{j=s+1}^{s+s'} q_j$ with the understanding that $n_1=n_2$ when $\tZ$ is irreducible. The cases $n_1=n_2 =1$ and $n_1=n_2=2$ are excluded as in the proof of Theorem \ref{B}.

We therefore have one of the two possibilities
\begin{enumerate}
\item $\Sigma_y = n \sum_{j=1}^s q_j$ with $sn=2d$ and $n\geq 3$, so that $s \leq \frac{2d}{3}$, or,
\item $\Sigma_y = n_1\sum_{j=1}^{s} q_j + n_2 \sum_{j=s+1}^{s+s'} q_j$ with $sn_1 = s'n_2 =d$ and $n_1 \geq 2$, so that $s\leq \frac{d}{2}$.
\end{enumerate}

As before, this enables us to define the rational map 
\[\mu\colon \mathbb{P}^1\times D\dashrightarrow \Sym^s C \quad y\longmapsto q_1+\cdots+q_s\]
which is non-constant by an argument similar to that in the proof of Theorem \ref{B}.

Assume that the image of $\mu$ is a curve. If a generic fiber $C'$ of $\mu$ is contracted by the Albanese map $a : \P^1\times D \ra \Alb (\P^1\times D) = \Jac (D)$, then $C'$ is necessarily a union of $\P^1$ fibers of the second projection $ \P^1\times D \ra D$. The map $\mu$ then factors through a finite map $D \ra \Sym^s C$. As the curves $C$ and $D$ are Hodge independent, it follows that the image of $\mu(\P^1 \times D)$ by the Albanese map $\Sym^s C \ra \Alb (\Sym^s C) = \Jac (C)$ is a point. Therefore the image of $\mu$ in $\Sym^s C$ is a linear system of dimension $1$ and degree $s\leq \frac{2d}{3}$. This contradicts the fact that $d < \frac{3}{2} \gon (C)$.

So the image of $\mu$ is a surface. Since $\P^1 \times D$ is ruled, the image of $\mu$ is either a one-parameter family of linear systems of dimension $1$ and degree $s$ or a single linear system of dimension $2$ and degree $s$. Neither case is possible because $s\leq \frac{2d}{3} < \gon (C)$.
    
For the bound on the degree of $a$, consider the projection map $\pi_D\colon \mathbb{P}^1\times D\rightarrow D$. By assumption, $(Z^*)^{1,0}\circ \pi^*_D\colon H^{1,0}(D)\rightarrow H^{1,0}(\Sym^2 C)$ is the zero map. By \cite[Prop 2.1]{{Passeri}} for generic $p\in \Sym^2 C$, $K_D$ cannot separate points in $ \pi_D(a^{-1}(p))$ unless $\deg (a)\ge \gon(D).$ This implies $\corrdeg(\Sym^2 C,\mathbb{P}^1\times D)\ge \gon(D)\cdot \min\left( \frac{3}{2}\gon (C), g_C -1\right)$.
\end{proof}

\section{Proof of Theorem D and Theorem E}\label{Proof of TheoremDE}
\begin{proof}[Proof of Theorem~\ref{D}]
We consider a correspondence as in \eqref{diag} and show that $\deg(b)\geq 4$ and describe $b^{-1}(y)$ for $y\in \Sym^2 D$ generic when $\deg(b)=4$.

If $\deg (b) =2$, taking a generic $y\in \Sym^2 D$, we have $b^{-1}(y)=\{P,P'\}$ where $P=p+q$, $P'=p'+q'\in \Sym^2 C$. Note that the four points are distinct. Then, by Theorem \ref{span}, the images of the points $p,p',q,q'$ span at most a line in the canonical space. It follows that they consist of two hyperelliptic pairs, i.e., without loss of generality, we have $p'=\iota(p)$ and $q'=\iota(q)$, where $\iota$ is the hyperelliptic involution. Hence, the restriction of the map $\Sym^2C\times \Sym^2D\longrightarrow ((\Sym^2C)/\Sym^2\iota)\times \Sym^2D$ to $Z$ has degree $2$ on its image $Z'$ whose projection to $\Sym^2 D$ has degree $1$. We deduce that $Z'$ is the graph of a dominant rational map $\Sym^2D\dashrightarrow (\Sym^2C)/\Sym^2\iota$. This last map gives rise to an injection
$$H^2_{\text{tr}}((\Sym^2C)/\Sym^2\iota,\mathbb{Q})=H^2_{\text{tr}}(\Sym^2C,\mathbb{Q})\longrightarrow H^2_{\text{tr}}(\Sym^2D,\mathbb{Q}),$$
contradicting the Hodge independence of $C$ and $D$.

If $\deg(b)=3$, taking a generic $y\in \Sym^2 D$, we have $b^{-1}(y)=\{P,P',P''\}$, where $P$, $P', P''\in \Sym^2 C$. We have either $P=p+q$, $P'=p'+q'$, $P''=p''+q''$, where all points are distinct or we have $P=p+p'$, $P'=p'+p''$, $P''=p''+p$, where $p,p',p''$ are distinct. In the first case, by Theorem \ref{span}, the images of the six points span a linear space of dimension at most $2$ in the canonical space. We can therefore assume, without loss of generality, that $p+p'$, $q+q''$, and $q'+p''$ lie in the hyperelliptic linear system. As in the proof of Theorem 4.3 in \cite{Bastianelli}, we see that the $3$ lines spanned by the images of $\{p,q\}$, $\{p',q'\}$, and $\{p'',q''\}$ are in special position with respect to $(g_C-3)$-planes, and Example 3.5 of \cite{Bastianelli} implies that the $3$ lines are contained in a plane $\Pi$ and meet in a single point. But the plane $\Pi$ meets the image of $C$ in exactly three non-collinear points, and the lines in question each pass through two of the points, so they cannot all meet in a common point. In the second case, the three points $p+p'+p''$ are parametrized by a point of $\Sym^2D$ giving a rational map $\Sym^2D\dashrightarrow \Sym^3C$ which is generically finite on its image. Since $g(C)>2$, the curve $C$ does not have a base-point-free $g^1_3$ by Theorem \ref{Castelnuovo}, so the composition $\text{Sym}^2D\dashrightarrow \text{Sym}^3C\dashrightarrow \text{Pic}^3(C)$ is generically finite onto its image. We therefore obtain a non-zero map $\left(\bigwedge^2 H^1(C,\mathbb{Q})\right)_{\text{tr}}\longrightarrow \left(\bigwedge^2 H^1(D,\mathbb{Q})\right)_{\text{tr}}$ which is not possible.

Finally, suppose that $\deg(b)=4$. Then $b^{-1}(y)=\{P_1,P_2,P_3,P_4\}$, $P_i=p_i+q_i$ for $i=1,\ldots, 4$. By Theorem \ref{span}, the points $\phi_{K_C}(p_i)$ and $\phi_{K_C}(q_i)$ span a space of dimension at most $3$, so we can easily see that they must consist of 4 points $\{x_1,x_2,x_3,x_4\}$. Let $\ell_i$ be the line spanned by the images of $p_i$ and $q_i$. Then the lines $\ell_i$ are in special position with respect to $(g_C-3)$-planes. But the lines $\ell_i$ connect two of the $x_j$. If the lines are distinct we can assume that $\ell_2$ intersects $\ell_1$ and $\ell_3$ in the same point $x_1$. We claim that $\ell_4$ must also pass through $x_1$. Otherwise, we can find a codimension two subspace passing through $x_1$ but which does not meet $\ell_4$, thereby contradicting the fact that the $\ell_i$ are in special position with respect to codimension two subspaces. It follows that the lines $\ell_i$ are not distinct. We can assume that $\ell_1=\ell_2$ is the line through $x_1$ and $x_2$ and $\ell_3=\ell_4$ is the line through $x_3$ and $x_4$. Then $Z$ is the preimage of a correspondence $Z'\subset \Sym^2\mathbb{P}^1\times \Sym^2 D$ under the map $\Sym^2C \times \Sym^2D\longrightarrow \Sym^2\mathbb{P}^1\times \Sym^2 D$, which is the symmetric square of the hyperelliptic map $\eta$ on the first factor.

For the second part, suppose that $\deg(a)=\deg(b)=4$, then, by the discussion above, $Z$ is the pull-back of a correspondence on $\text{Sym}^2\mathbb{P}^1\times\text{Sym}^2\mathbb{P}^1$ which maps birationally to each factor. The conclusion follows at once.
\end{proof}
\begin{proof}[Proof of Theorem \ref{corr.deg.thm}]
Let $C$ be a very general $k$-gonal of genus $g>4k^2-2k+2$ and $Z$ a correspondence between $\Sym^2C$ and $Y$, with $\deg(b)\le k^2$ satisfying $$\textup{Hom}_{\textup{HS}}(H^2(Y,\mathbb{Q})_{\textup{tr}},(\wedge^2H^1(C,\mathbb{Q}))_{\textup{tr}})=\textup{Hom}_{\textup{HS}}(H^1(Y,\mathbb{Q}),H^1(C,\mathbb{Q}))=0.$$
We show that $h^0((\Sigma_y)_{\text{red}})\geq 2$, so that Proposition \ref{Larson} implies that $(\Sigma_y)_{\text{red}}\geq E$ for some $E\in |H|$. First, consider $p+q\in b^{-1}(y)$ and let $\Pi$ be the span of $\sigma_y\setminus\{p,q\}$. If $h^0((\Sigma_y)_{\text{red}}-p-q)\geq 2$, we are done. So we can assume that $h^0((\Sigma_y)_{\text{red}}-p-q) =1$. Then $\Pi$ is incident to the span of any divisor $p'+q'\in b^{-1}(y)\setminus \{p+q\}$ and, therefore, must be incident to the line $\ell$ spanned by $p+q$ by Theorem \ref{lines}. If $|\sigma_y|=N$ then $\dim \ \Pi=N-3$ and the span of $\Pi$ and $\ell$ has dimension $\leq N-2$ and its intersection with $C$ contains $\sigma_y$. It follows from the geometric version of the Riemann--Roch theorem that $h^0((\Sigma_y)_{\text{red}})\geq 2$.

Proposition~\ref{Larson} now gives rise to a partition of $\sigma_y$ into two sets $\sigma_y'$ and $\sigma_y''$, the first being partitioned into $m$ fibers of the $k$-gonal map, and the second, the fixed part, admitting no such partition. Let $N''$ be the cardinality of $\sigma_y''$ for $y\in Y$ generic. We first show that $N''=0$. Note that $h^0(\sum_{p\in \sigma_y''}p)=1$ by Proposition \ref{Larson}, and our Hodge independence hypothesis implies that the map $Y\dashrightarrow \text{Pic}^{N''}C$ given by $y\mapsto \mathcal{O}_C(\sum_{p\in \sigma_y''}p)$ must be constant. We deduce that $\sigma_y''$ does not depend on $y$. But this contradicts the fact that for $y\in Y$ generic the fiber $b^{-1}(y)$ consists only of generic elements of $\Sym^2 C$.

We are therefore reduced to the situation in which $\sigma_y$ is partitioned into the disjoint supports of elements of the $k$-gonal linear system $|H|$. We will consider a graph $G_y$ with vertex set $\sigma_y$ and an edge between $p$ and $p'$ if $p+p'\in b^{-1}(y)$. The isomorphism type of the graph $G_y$ is constant over a non-empty open in $Y$ and let $G_y=:G=(V,E)$ be this graph. Our discussion above implies that $G$ is an $m$-partite graph with each set $V_i$, $1\leq i\leq m$, in the partition corresponding to a fiber of the $k$-gonal map of $C$. Moreover, the vertices of $G$ can have at most two different degrees. Indeed, if there were edges of different degrees $d_1,d_2,\ldots, d_s$, then considering edges between vertices of degree $d_i$ and $d_j$ would provide a non-trivial partition of the edge set, violating irreducibility of $Z$. The same reasoning shows that if there are two distinct degrees $d_1,d_2$ then every vertex of degree $d_1$ is adjacent only to vertices of degree $d_2$, and every edge of degree $d_2$ is adjacent only to verices of degree $d_1$.

Observe that there cannot be integers $1\leq i<j\leq m$ and distinct vertices $p_1,p_2\in V_{i}$ and $q_1,q_2\in V_{j}$ such that there is an edge between $p_s$ and $q_t$ if and only if $s=t=1$. We will call this the \emph{forbidden configuration}. Indeed, if there are such vertices and $V_i=\{p_1,\ldots, p_k\}$, $V_j=\{q_1,\ldots, q_k\}$, let $\Pi$ be the span of $p_3,\ldots, p_k, q_3, \ldots, q_k$, together with all the vertices in $V\setminus(V_i\cup V_j)$. Recall that $b^{-1}(y)=\{P_1,\ldots, P_{\deg(b)}\}$, where $P_s\in \text{Sym}^2C$, and we let $\ell_s$ be the line spanned by the support of $P_s$. Then $\Pi$ is adjacent to every line $\ell_s$ aside from the one corresponding to the edge connecting $p_1$ and $q_1$. Indeed, $\Pi$ has dimension at most $(m-2)(k-1)-1+2(k-2)=m(k-1)-3$. If $\Pi$ were adjacent to the line between $p_1$ and $q_1$ then the span of $\Pi$ and $p_1$ would have dimension at most $m(k-1)-2$ and meet $C$ along every point of $V$, forcing $h^0(\sum_{p\in V}p)=m+2$, contradicting Proposition \ref{Larson}. The existence of $\Pi$ now contradicts Theorem \ref{lines}.

The non-existence of forbidden configurations has the following implication: given integers $1\leq i,j\leq m$, with $i\neq j$ and $p_1,p_2\in V_i$, the subset $N_{p_1}$ of vertices in $V_j$ which are non-adjacent to $p_1$ is either equal to the subset $N_{p_2}$ of vertices in $V_j$ which are non-adjacent to $p_2$ or it is disjoint. Indeed, if these sets intersect but are not equal, without loss of generality, there is a $q_2\in N_{p_1}\cap N_{p_2}$ and a $q_1\in N_{p_2}\setminus N_{p_1}$. This provides a forbidden configuration.

Next, we use the non-existence of the forbidden configuration to show that $G$ must in fact be regular. If $G$ has vertices of distinct degrees $d_1$ and $d_2$, then arguing as before we see that, without loss of generality, the vertices of degree $d_1$ (resp. $d_2$) are those in $\bigcup_{i=1}^{m_1}V_i$ (resp. $\bigcup_{i=m_1+1}^{m}V_i$). We can also assume that $d_1< d_2$, so that $m_1> m_2:=m-m_1$. We will first show that $m_1\leq 2$. Indeed, if $m_1\geq 3$ then $d_1=\deg(b)/m_1k\leq k^2/m_1k\leq k/3$. Then given $p,p'\in V_i$ with $i\leq m_1$ and $j>m_1$ we see that the sets $N_p$ and $N_{p'}$ of vertices in $V_j$ non-adjacent to $p$ and $p'$ must coincide since they cannot be disjoint. Choosing $j$ such that $N_p$ is not all of $V_j$, we see that points adjacent to $p$ in $V_j$ have degree at least $k$, forcing $d_2\geq k$, and therefore $m_2=1$. So in this situation we see that $V=V_1\cup\ldots\cup V_{m_1}\cup V_{m_1+1}$ and there is an edge between every vertex of $\bigcup_{i=1}^{m_1}V_i$ and every vertex of $V_{m_1+1}$. But the fact $m_1>m_2$ contradicts the fact that $G$ has at most $k^2$ edges.

Next, we consider the case in which $m_1=2$, so that $m_2=1$. For all $p,p'\in V_i$, $i=1,2$, the sets $N_p$ and $N_{p'}$ of vertices in $V_3$ non-adjacent to $p$ and $p'$ are either equal or disjoint. If they are equal for all $p,p'\in V_i$ we are in the same situation as above and there is an edge between every vertex of $V_1\cup V_2$ and every vertex of $V_3$, contradicting again the fact that $\deg(b)=|E|\leq k^2$. Finally, if there are $p,p'\in V_1$ whose non-adjacent sets are disjoint then we must have $\deg(b)=k^2$ and these non-adjacent sets have cardinality $k/2$. This gives a partition of $V_1$ into two subsets $V_1^+$ and $V_1^-$ according to non-adjacency sets. By a standard irreducibility argument there must be $q,q'\in V_2$ with distinct non-adjacency sets as well, giving a partition $V_2=V_2^+\cup V_2^-$. Moreover, we get subsets $V_{3,i}^{\pm}$ for $i=1,2$ where $V_{3,i}^{\pm}$ is the set of vertices in $V_3$ which are adjacent to $V_i^{\pm}$. By standard irreducibility arguments there are two possibilities up to permuting the plus and minus: (a) $V_{3,1}^{\pm}=V_{3,2}^{\pm}$, or (b) $V_{3}$ is partitioned into four sets of size $k/4$ which are $V_{3}^{\pm\pm}:=V_{3,1}^{\pm}\cap V_{3,2}^{\pm}$.

Now consider the rational map $Y\dashrightarrow \text{Sym}^2\mathbb{P}^1\times \mathbb{P}^1$ taking $y$ to $(t_1+t_2,t_3)$, where $\eta^{-1}(t_i)=V_i$. Let $Y'\rightarrow Y$ be a double cover making the following diagram commute
$$\begin{tikzcd}
    Y'\ar[r,dashed]\ar[d]& (\mathbb{P}^1)^2\times \mathbb{P}^1 \ar[d]\\
    Y \ar[r,dashed] & \Sym^2\mathbb{P}^1\times \mathbb{P}^1.
\end{tikzcd}$$
Let $Z'\subset Z_{Y'}$ be the component whose fiber over a generic $y'=(y,(t_1,t_2,t_3))$ is the set of edges between $V_1$ and $V_3$, and $a',b'$ be its projection maps. Then $\deg(b')=\deg(b)/2=k^2/2$ and $\deg(a')=\deg(a)$. Moreover there is a correspondence $Z'^{c}$ between $\Sym^2C$ and $Y'$ whose fiber over a general $y'=(y,(t_1,t_2,t_3))$ corresponds to pairs in $V_1\times V_3$ which are not connected by an edge. It is easy to see that $Z'+Z'^c$ is birational to the fiber product of $\Sym^2\eta$ with a map $\psi: Y'\dashrightarrow \Sym^2\mathbb{P}^1$, so that $2\deg(a)=2\deg(a')=\deg (\psi)$. Let $U\subset \Sym^2\mathbb{P}^1$ be an open set over which $\Sym^2\eta$ is \'etale and such that there is an open set $V\subset Y'$ with $\psi|_V: V\rightarrow \psi(V)\subset U\subset \Sym^2\mathbb{P}^1$ also \'etale. Recall that the monodromy group $M$ of $\Sym^2\eta$ is $S_k\times S_k$. We claim that the image of the composition $\pi_1(V)\longrightarrow \pi_1(U)\longrightarrow  M$ must be contained in $(S_{k/2})^4\rtimes(\mathbb{Z}/2\times \mathbb{Z}/2)$, the subgroup of $S_k\times S_k$ that preserve partitions $V_1=V_1^+\cup V_1^-$ and $V_3=V_3^+\cup V_3^-$. Indeed, the fiber of $Z'$ over a generic point $(y',(t_1,t_2,t_3))\in Y'$ has a natural partition into edges between $V_1^\pm$ and $V_3^\pm$. It follows that the image of $\pi_1(V)$ in $\pi_1(U)$ has index a multiple $\frac{1}{4}{k \choose k/2}^2$, and therefore that $\deg(a)$ divides $ \frac{1}{8}{k \choose k/2}^2$.

Next, we turn our attention to the case in which $G$ is a regular graph. Let us first see that this forces $m$ to be at most $4$. Indeed, $G$ is $2\deg(b)/(km)$-regular and if $m>4$ then $2\deg(b)/(km)\le 2k/m<k/2$. For $p,p'\in V_i$ and a set $V_j$ with $j\neq i$ the sets $N_p$ and $N_{p'}$ are either equal or disjoint, but their cardinality forces them to be equal. However we can choose $i,j$ and $p\in V_i$ such that $N_p$ is a proper subset of $V_j$, and given $q\notin N_p$ it follows that $q$ is adjacent to every $p'\in V_i$, contradicting the fact that $G$ is $2\deg(b)/(km)$-regular.

We now give similar, yet more intricate, arguments to rule out $m=3,4$. For $m=4$ the same argument as above holds provided that $\deg(b)<k^2$. In case of equality, if there are $i,j$ and $p\in V_i$ such that $N_p\subset V_j$ is a proper subset of cardinality greater than $k/2$, we deduce again that $N_{p'}=N_p$ for every $p'\neq p$, providing again a contradiction as above. The remaining possibility is that every $p\in V$ there is only one $j$ such that $p$ is adjacent to a vertex in $V_j$, and $p$ is adjacent to $k/2$ vertices in $V_j$. Now suppose that $p\in V_i$ and we consider $p'\in V_i$ which is not incident to the same vertices in $V_j$ as $p$. Then since $p'$ must be incident to some vertex in $V_j$, we deduce that $N_p=N_{p'}^c$. This implies that vertices in $V_i$ are only adjacent to vertices in $V_j$. Without loss of generality, we have partitions of each $V_i$ into two subsets of cardinality $k/2$, which we denote $V_i^+$, $V_i^-$ and the only edge are between $V_1^+$ and $V_2^+$, $V_1^-$ and $V_2^-$, $V_3^+$ and $V_4^+$, $V_3^-$ and $V_4^-$. But then the generic fiber $b^{-1}(y)$ is generically partitioned into two sets of size $k^2/2$, namely the edges between $V_1$ and $V_2$ and those between $V_3$ and $V_4$.

We therefore get a map $Y\dashrightarrow \text{Sym}^2(\text{Sym}^2\mathbb{P}^1)$ taking $y$ to $(t_1+t_2)+(t_3+t_4)$, where $\eta^{-1}(t_i)=V_i$. Let $Y'\rightarrow Y$ be a double cover making the following diagram commute
$$\begin{tikzcd}
    Y'\ar[r,dashed]\ar[d]& \Sym^2\mathbb{P}^1\times \Sym^2\mathbb{P}^1 \ar[d]\\
    Y \ar[r,dashed] & \text{Sym}^2(\text{Sym}^2\mathbb{P}^1).
\end{tikzcd}$$

Let $Z'\subset Z_{Y'}$ be the component whose fiber over a generic $y'=(y,(t_1+t_2,t_3+t_4))$ is the set of edges between $V_1$ and $V_2$, and $a',b'$ be its projection maps. Then $\deg(b')=\deg(b)/2=k^2/2$ and $\deg(a')=\deg(a)$. Moreover there is a correspondence $Z'^{c}$ between $\Sym^2C$ and $Y'$ whose fiber over a general $y'=(y,(t_1+t_2,t_3+t_4))$ corresponds to pairs in $V_1\times V_2$ which are not connected by an edge. It is easy to see that $Z'+Z'^c$ is birational to the fiber product of $\Sym^2\eta$ with a map $\psi: Y'\dashrightarrow \Sym^2\mathbb{P}^1$, so that $2\deg(a)=2\deg(a')=\deg (\psi)$. Let $U\subset \Sym^2\mathbb{P}^1$ be an open set over which $\Sym^2\eta$ is \'etale and such that there is an open set $V\subset Y'$ with $\psi|_V: V\rightarrow \psi(V)\subset U\subset \Sym^2\mathbb{P}^1$ also \'etale. Recall that the monodromy group $M$ of $\Sym^2\eta$ is $S_k\times S_k$. As above, the image of the composition $\pi_1(V)\longrightarrow \pi_1(U)\longrightarrow  M$ must be contained in $(S_{k/2})^4\rtimes(\mathbb{Z}/2\times \mathbb{Z}/2)$. It follows that the image of $\pi_1(V)$ in $\pi_1(U)$ has index a multiple $\frac{1}{4}{k \choose k/2}^2$, and therefore that $\deg(a)$ divides $ \frac{1}{8}{k \choose k/2}^2$.

Next, we rule out $m=3$. Note that $G$ is $(2\deg(b)/3k)$-regular. We can also assume that there are $\deg(b)/3$ edges between $V_i$ and $V_j$ for any $i\neq j$. Else this would single out a subset $\{i,j\}\subset \{1,2,3\}$, and thus the edges between $V_i$ and $V_j$, violating irreducibility of $Z$. Observe that no vertex $p\in V_i$ is adjacent to $(2\deg(b)/3k)$ elements of $V_j$. Suppose for simplicity that $i=1$ and $j=2$. Then would be $p$ adjacent to no vertex in $V_3$. There is a vertex $p'\in V_1$ adjacent to some vertex $q'\in V_3$ and a vertex $q\in V_3$ which is not adjacent to $q'$. Then ${p,p',q,q'}$ gives a forbidden configuration. Now consider a vertex $p\in V_1$. Without loss of generality it is incident to $\leq \deg(b)/3k\leq k/3$ element of $V_2$. Given $q'\in V_2$ which is not incident to $p$ then it is incident to some $p'\in V_1$. We deduce that there are $p,p'\in V_1$ with distinct non-empty sets of adjacent vertices in $V_2$, that of $p$ having cardinality $\geq 2k/3$ and that of $p'$ having cardinality $\geq k-2\deg(b)/3k\geq k/3$. Since these non-adjacency sets cannot intersect we deduce that equality holds throughout, so that $\deg(b)=k^2$. Moreover, every element of $V_1$ is adjacent to $k/3$ vertices of $V_2$ and $k/3$ vertices of $V_3$. But the fact that the graph has regularity $2k/3$ implies that not every vertex in $V_1$ can have the same non-adjacency sets. Given $p,p'\in V_1$ with distinct non-adjacency sets in $V_2$, since these sets have cardinality $2k/3$ they must intersect, providing a forbidden configuration.

We have therefore established that $m=2$ and we now show that $G$ must be a complete bipartite graph which establishes the main theorem. Note that by the same arguments used to rule out $m\geq 4$ the graph $G$ must have regularity at least $k/2$. We claim that if it is not a complete bipartite it must have regularity exactly $k/2$. Note that we have a rational map $Y\dashrightarrow \text{Sym}^2\mathbb{P}^1$ taking $y$ to $t_1+t_2$, where $\eta^{-1}(t_i)=V_i$. Letting $\tilde{Y}\longrightarrow \text{Sym}^2\mathbb{P}^1$ be the resolution of indeterminacy of the map above, the surface $Z$ is the image of a component of the fiber product of $\Sym^2C\times_{\Sym^2\mathbb{P}^1}\tilde{Y}$ in $\Sym^2C\times Y$. Since this fiber product is pulled back from a cycle in $\text{Sym}^2\mathbb{P}^1\times \tilde{Y}$, it too acts as $0$ on transcendental cohomology. Accordingly, the sum of the components different from $Z$ acts as $0$ on transcendental cohomology. This sum of components corresponds to a bipartite graph $G'$ which has the same edge set as $G$ and vertex set the complement of the edge set of $G$ in $(V_1\times V_2)\cup (V_2\times V_1)$. This graph also cannot have forbidden configurations, which forces it to be at most $k/2$-regular.

Now suppose that $G$ is not complete. It is $k/2$ regular and $p,p'\in V_1$ either have equal or complementary adjacency sets (and similarly for vertices in $V_2$). The only possibility is that $k$ is even, there are partitions of $V_1$ and $V_2$ into two subsets of cardinality $k/2$ each, which we denote $V_1^+,V_1^-,V_2^+,V_2^-$, and $E=(V_1^+\times V_2^+)\cup (V_2^+\times V_1^+)\cup (V_1^-\times V_2^-)\cup (V_2^-\times V_1^-)$. 

If this configuration arises we can define a rational map $Y\dashrightarrow \text{Kum}(\text{Pic}^0(C))$ given by $y\mapsto \sum_{p\in V_1^+\cup V_2^+}p-\sum_{p\in V_1^-\cup V_2^-}p$. We check that this map is generically finite on its image so that $\text{Hom}_{\text{HS}}(H^2(\Sym^2C,\mathbb{Q})_{\text{tr}}, H^2(Y,\mathbb{Q})_{\text{tr}})\neq 0$. To this end, consider the normalization $X$ of the irreducible curve $\{(t,A,B): A,B\in \Sym^{k/2}C, A+B=\sum_{p\in \eta^{-1}(t)}p\}$. It suffices to show that the image of $X\longrightarrow \text{Pic}^0(C)$ given by $(t,A,B)\mapsto A-B$ is a curve of general type because $Y\dashrightarrow \text{Kum}(\text{Pic}^0(C))$ fits into a commutative diagram 
\[\begin{tikzcd}
    Y' \ar[r,dashed]\ar[d, "2:1"] & \Sym^2 X  \ar[r] & \text{Pic}^0(C)\ar[d] \\
    Y \ar[rr,dashed] & & \text{Kum}(\text{Pic}^0(C)).
\end{tikzcd}
\]
First, $X\longrightarrow \text{Pic}^0(C)$ cannot be constant, or else $A-B$ and $A+B$ would not depend on $(t,A,B)\in X$ generic. This would imply that $2A$ and $2B$ are constant, and therefore that $A$ and $B$ are constant. But then $h^0(A),h^0(B)$ would be at least $2$, so that $h^0(A+B)\geq 3$, which contradicts the genericity of $C$ in the $k$-gonal locus. To conclude, it remains to show that the image of $X\rightarrow \text{Pic}^0(C)$ is not a subtorus of dimension one. This holds because the Jacobian of a general $k$-gonal curve is simple.
\end{proof}

\begin{proof}[Proof of Corollary \ref{corrdeg}]
By hypothesis, $C$ and $D$ are two very general $k_C$-gonal and $k_D$-gonal curves, so we can apply Theorem \ref{corr.deg.thm} to get that $\textup{corr.deg}(\Sym^2 C, \Sym^2 D)\ge k_C^2k_D^2.$
By considering the correspondence obtained by taking fiber product of $\Sym^2 \eta_C$ and $\Sym^2 \eta_D$, we have $\textup{corr.deg}(\Sym^2 C, \Sym^2 D)= k_C^2k_D^2.$ As for the case of equality, one easily sees that if $4\nmid k_C,k_D$ the same theorem implies that the image of $Z$ in $\Sym^2 C\times \Sym^2 D$ is the preimage of a surface $Z'\subset \mathbb{P}^2\times \mathbb{P}^2$ by the map $\Sym^2\eta_C\times \Sym^2\eta_D$. But then $Z'$ maps birationally to each factor, so that it is the graph of a Cremona transformation $\psi: \mathbb{P}^2\dashrightarrow \mathbb{P}^2$. It follows that the image of $Z$ in $\Sym^2 C\times \Sym^2 D$ is the fiber product of $\Sym^2\eta_C$ with $\psi^{-1}\circ \Sym^2 \eta_D$. Now suppose that $4|k_C$ and $k_C\neq 4$. Using the last statement in Theorem \ref{corr.deg.thm} we get either that $Z$ is the preimage of a surface in $\mathbb{P}^2\times \mathbb{P}^2$, or that
$$\deg(a)\geq\frac{1}{8}\binom{k_C}{k_C/2}\geq \frac{1}{8}\binom{k_C}{4}\geq k_C^2\left(\frac{(k_C-1)(k_C-2)(k_C-3)}{4}\right)^2>k_C^2\geq k_D^2.$$
Finally, if $k_C=4$ and $Z$ is not the preimage of a surface in $\mathbb{P}^2\times \mathbb{P}^2$ then $8\deg(a)=8k_D^2$ is divisible by $36$, so that $3$ divides $k_D$.
\end{proof}

\section{Proof of Theorem \ref{autocorr}}\label{Proof of TheoremGH}
\begin{proof}
    Let $Z\subset (\text{Sym}^2C)^2$ be a correspondence different from the diagonal and suppose that $\deg(b)\leq 2(k-1)$. Since $Z_*=\alpha\cdot \text{id}_{H^{2,0}(\Sym^2C)}$ for some $\alpha\in \mathbb{Z}$ the cycle $\Gamma:=Z-\alpha\Delta\in Z^2((\Sym^2C)^2)$ acts as $0$ on holomorphic $2$-forms. It follows that either $b^{-1}(p+q)\cup\{p+q\}$ (if $\alpha\neq 0$) or $b^{-1}(p+q)$ (if $\alpha=0$) satisfies the Cayley--Bacharach condition with respect to $|K_{\Sym^2C}|$ for $p+q\in \Sym^2C$ generic. Observe that $p+q\not\in b^{-1}(p+q)$ since $Z$ is irreducible and $p+q\in \Sym^2C$ is generic. Moreover, again by irreducibility either
    \begin{enumerate}
        \item  every element of $b^{-1}(p+q)$ is of the form $p+x$ or $q+x$, or
        \item no element is.
    \end{enumerate}In the first case, there must be as many elements of $b^{-1}(p+q)$ of the form $p+x$ as there are of the form $q+x$, or else we could distinguish $p$ and $q$ and construct a rational section of the quotient map $C^2\longrightarrow \text{Sym}^2C$.
    
    We now show that $h^0(\sum_{x\in\{p,q\}\cup \sigma_{p+q}}x)\geq 2$. Consider a pair $p'+q'\in b^{-1}(p+q)$ and let $\Pi$ be the span of $(\sigma_{p+q}\cup \{p,q\})\setminus \{p',q'\}$. If $h^0(\sum_{x\in \sigma_{p+q}\cup\{p,q\}}x)=1$ then $\dim(\Pi)=N-3$, where $N=|\sigma_{p+q}\cup\{p,q\}|$, and $\Pi$ is $(N-2)$-secant to $C$. Then $\Pi$ is incident to the line spanned by $p$ and $q$ and incident to all the lines which are spans of elements of $b^{-1}(p+q)$, aside from the line $\ell$ through $p'$ and $q'$. To see that $\Pi$ is not incident to $\ell$, observe first that $\Pi$ does not contain $p'$, or else it would be $(N-1)$-secant to $C$, forcing $h^0(\sum_{x\in \sigma_{p+q}\cup\{p,q\}}x)\geq 2$. If $\Pi$ were incident to $\ell$ then the span of $\Pi$ and $p'$ would have dimension $N-2$ and be $N$-secant to $C$, again forcing $h^0(\sum_{x\in \sigma_{p+q}\cup\{p,q\}}x)\geq 2$.

Now by Proposition \ref{Larson} and the assumption that $g>6k-2$ the set $\sigma_{p+q}\cup\{p,q\}$ contains the supports of an element of the $g^1_k$ on $C$. Observe that since $p+q\in \Sym^2C$ is generic, the points $p$ and $q$ do not both belong to the support of an element of the $g^1_k$. In case (1), either (1a) $p$ and $q$ both lies in (distinct) supports $S_p=\{p=p_1,\ldots, p_k\}$ and $S_q=\{q=q_1,\ldots, q_k\}$ of elements of the $g^1_k$ contained in $\sigma_{p+q}$, or (1b) $\sigma_{p+q}\setminus\{p,q\}$ contains the support of an element of the $g^1_k$.

In case (1a), by irreducibility of $Z$ we must have $\sigma_y=S_p\cup S_q$. Moreover, since the points of $b^{-1}(p+q)$ are generic for $p+q\in \Sym^2 C$ generic, we deduce that $b^{-1}(p+q)\subset \{p+x, q+x': x\in S_q, y\in S_p\}\setminus \{p+q\}$, but by definition of $\sigma_y$ this must be an equality. But then $Z=\delta_\eta$ since they have the same fiber over a generic point.

In case (1b), by irreducibility of $Z$ the set $\sigma_{p+q}\setminus \{p,q\}$ is partitioned into the supports of elements of the $g^1_k$, and we let $m$ be the number of such elements. Since $\deg(b)\leq 2(k-1)$, we must have $m=1$ and for every $x\in \sigma_{p+q}\setminus\{p,q\}$ only one of $x+p$ and $x+q$ lies in $b^{-1}(p+q)$. This situation gives rise to a partition of $\sigma_{p+q}\setminus \{p,q\}$ into two sets of equal size, and therefore to a rational map $ \varphi: C^2\dashrightarrow X$, given by $(p,q)\mapsto \{\sum_{x\in C, x+p\in b^{-1}(p+q)}x, \sum_{x\in C, x+q\in b^{-1}(p+q)}x\}$, where $X$ is the normalization of the irreducible curve $$\left\{(t,A,B): A+B=\sum_{p\in \eta^{-1}(t)}p\right\}\subset \mathbb{P}^1\times \Sym^{k/2}C\times \Sym^{k/2}C ,$$ as in the proof of Theorem \ref{corr.deg.thm}. Now the projection $\text{pr}_2: X \longrightarrow \Sym^{k/2}C$ is non-constant and its image must be of general type by genericity of $C$ in the $k$-gonal locus. But since maps from $C$ to another curve of general type are rigid the map $\varphi$ must factor through one of the projections, say $\text{pr}_1$. But since $\varphi$ is $\mathbb{Z}/2\mathbb{Z}$ equivariant for the permutation action on $C^2$ and $X$, we deduce that $\varphi$ is constant, providing a contradiction.

Next, we handle case (2). Again $\sigma_{p+q}\cup\{p,q\}$ contains the support of an element of the $g^1_k$. Suppose there is such a support $S_p=\{p=p_1,p_2,\ldots, p_k\}$ containing $p$. Then there is another $S_q$ containing $q$. Moreover, $\sigma_{p+q}\cup\{p,q\}=S_p\cup S_q$, or else by irreducibility of $Z$ and genericity of $p+q$ every element $p'+q'\in b^{-1}(p+q)$ would satisfy $|\{\eta(p'),\eta(q')\}\cap  \{\eta(p),\eta(q)\}|=1$. But then $\deg(b)\geq 2(k-1)$ and equality is satisfied if and only if for every $p'\in S_p$ (resp. $q'\in S_q$) there is a unique $q'\in (\sigma_{p+q}\cup\{p,q\})\setminus(S_p\cup S_q)$ (resp. $p'$ in the same set) satisfying $p'+q'\in b^{-1}(p+q)$. Now let $\Pi$ be a generic codimension two space containing the span of $S_q$ and $p_3,\ldots, p_k$. This linear space is incident to the line between $p$ and $q$ as well as the line spanned by $p'+q'$ for every $p'+q'\in b^{-1}(p+q)$ different from $p_2+p_2'$, where $p_2'$ is the unique element in $(\sigma_{p+q}\cup\{p,q\})\setminus(S_p\cup S_q)$ such that $p_2+p_2'\in b^{-1}(p+q)$. Indeed, if $\Pi$ were incident to the line between $p_2$ and $p_2'$ then its span with $p_2'$ would contain $p_2$, contradicting Proposition \ref{Larson}
.
 What we have shown is that $Z$ is contained in $\Sym^2C\times_{\Sym^2\eta} \Sym^2C$, since the fiber of $Z$ over a generic $p+q$ is contained in the fiber of this locus. This shows that $Z=\delta_\eta$.

\end{proof}

\bibliographystyle{amsalpha}
\bibliography{biblio}

\vspace*{1cm}

{\raggedright
\small Department of Mathematics, University of California San Diego, La Jolla, CA 92093 \\
\small \textit{Email address}: \href{mailto:your.email@example.com}{eizadi@ucsd.edu}\\
}
{\raggedright
\small Instituto Nacional de Matemática Pura e Aplicada, Rio de Janeiro, Brazil, RJ, 22460-320 \\
\small \textit{Email address}: \href{mailto:your.email@example.com}{olivier.martin@impa.br}\\
}
{\raggedright
\small Department of Mathematics, University of California San Diego, La Jolla, CA 92093 \\
\small \textit{Email address}: \href{mailto:your.email@example.com}{jiz185@ucsd.edu}\\
}

\end{document}